\documentclass[reqno, 12pt]{amsart}
\usepackage{dsfont}
\usepackage{amssymb}
\usepackage{mathrsfs}
\usepackage{enumitem}
\usepackage{comment}
\usepackage[backend=biber, style=alphabetic, url=false]{biblatex}
\usepackage[pdfstartview=FitH, pdfborder={0 0 0}, colorlinks=true, citecolor=blue, linkcolor=blue]{hyperref}
\usepackage{aliascnt}

\theoremstyle{plain}
\newtheorem{theorem}{Theorem}[section]

\newaliascnt{conjecture}{theorem}

\aliascntresetthe{conjecture}

\newaliascnt{corollary}{theorem}
\newtheorem{corollary}[corollary]{Corollary}
\newtheorem*{corollary*}{Corollary}
\aliascntresetthe{corollary}

\newaliascnt{lemma}{theorem}
\newtheorem{lemma}[lemma]{Lemma}
\aliascntresetthe{lemma}

\newaliascnt{fact}{theorem}

\aliascntresetthe{fact}

\newaliascnt{claim}{theorem}

\aliascntresetthe{claim}

\newaliascnt{proposition}{theorem}
\newtheorem{proposition}[proposition]{Proposition}
\aliascntresetthe{proposition}

\theoremstyle{definition}

\newaliascnt{definition}{theorem}

\aliascntresetthe{definition}

\newaliascnt{example}{theorem}

\aliascntresetthe{example}

\theoremstyle{remark}

\newaliascnt{remark}{theorem}

\newtheorem*{remark*}{Remark}
\aliascntresetthe{remark}

\numberwithin{equation}{section}

\newcommand{\R}{\mathbb R}
\newcommand{\HH}{\mathcal H}
\newcommand{\N}{\mathcal N}
\newcommand{\J}{\mathcal J}
\newcommand{\A}{\mathcal A}
\newcommand{\Cgood}{\mathcal C}
\newcommand{\PL}{\mathrm{PL}}
\newcommand{\clB}{\overline B}
\newcommand{\eps}{\varepsilon}
\newcommand{\angK}{\widetilde\angle_k}
\DeclareMathOperator{\hes}{Hess}
\DeclareMathOperator{\diam}{diam}
\DeclareMathOperator{\vol}{vol}
\DeclareMathOperator{\sv}{sv}
\DeclareMathOperator{\rank}{rank}
\DeclareMathOperator{\dist}{dist}

\newcommand{\diff}{\cong_{\mathrm{diff}}}
\newcommand{\gh}{\xrightarrow{\mathrm{GH}}}
\hypersetup{pdftitle={Differentiable stability outside a set of codimension seven}}
\DeclareMathOperator{\Sing}{Sing}
\newcommand{\TOP}{\mathrm{TOP}}
\begin{document}
\raggedbottom
\title[Differentiable stability and codimension seven]{Differentiable stability outside a set of codimension seven}
\author[J.~Ge]{Jian Ge}
\address[Ge]{School of Mathematical Sciences, Laboratory of Mathematics and Complex Systems, Beijing Normal University, Beijing 100875, P. R. China.}
\email{jge@bnu.edu.cn}
\thanks{JG is partially supported by the NSFC (No. 12371049) and the Fundamental Research Funds for the Central Universities.}

\author[C.~Qian]{Chao Qian}
\address[Qian]{School of Mathematics and Statistics, Beijing Institute of Technology, Beijing
100081, P.R. China}
\email{6120150035@bit.edu.cn}
\thanks{CQ is partially supported by the NSFC (No. 12371048).}

\author[Wilderich Tuschmann]{Wilderich Tuschmann}
\address[Tuschmann]{Karlsruhe Institute of Technology, Karlsruhe 76131, Germany}
\email{wilderich.tuschmann@kit.edu}

\date{Draft of December 15, 2026}

\begin{abstract}
	Suppose $M_i^n\gh X^n$, where the $M_i$ are closed Riemannian manifolds with $\sec\ge k$. For $n\ge7$ and all sufficiently large $i,j$, we construct a homeomorphism $M_i\to M_j$ which is a diffeomorphism outside a closed set of Hausdorff dimension at most $n-7$. This bound is sharp in every dimension $n\ge7$. In dimension seven, the exceptional set can be taken to be any prescribed point. We also prove PL stability in all dimensions and differentiable stability in dimensions at most six.
\end{abstract}
\maketitle
\vspace{-\baselineskip}

\section{Introduction}\label{sec:introduction}

Let $X$ be the Gromov--Hausdorff limit of closed Riemannian $n$-manifolds $M_i$ with a common lower sectional curvature bound. Since triangle comparison passes to the limit, $X$ is an Alexandrov space. For the structure of such spaces see Burago, Gromov and Perelman \cite{BGP} and Alexander, Kapovitch and Petrunin \cite{AKP}.

If $\dim X=n$, Perelman's stability theorem \cite{Kap07} gives homeomorphisms $M_i\to X$ for all large $i$. Grove and Wilhelm \cite[p.~201]{GW} asked whether the $M_i$ are eventually diffeomorphic. Since an exotic $7$-sphere and the standard sphere can have the same limit \cite{GQTT}, we ask how small the singular set of a homeomorphism can be.

\begin{theorem}\label{thm:stability}
	Let $(M_i^n,g_i)$ be closed connected Riemannian manifolds, $n\ge1$, satisfying
	\begin{equation}\label{eq:bounds}
		\sec_{g_i}\ge k,\qquad \diam M_i\le D,\qquad \vol M_i\ge v>0 .
	\end{equation}
	Suppose $M_i\gh X$ and let $\varphi_i:M_i\to X$ be Gromov--Hausdorff approximations with errors tending to zero. For every $\eps>0$ and all large $i,j$ there is a homeomorphism $f:M_i\to M_j$ with
	\begin{equation}\label{eq:marked}
		\sup_{x\in M_i}d_X\bigl(\varphi_i(x),\varphi_j(f(x))\bigr)<\eps
	\end{equation}
	such that $f:M_i\setminus S\to M_j\setminus f(S)$ is a diffeomorphism. Here $S$ and $f(S)$ are unions of simplices of dimension at most $n-7$ in smooth triangulations of $M_i$ and $M_j$, respectively. For $n=7$ we can take $S$ to be any prescribed point of $M_i$.

	There is also a PL homeomorphism $F:M_i\to M_j$ in these triangulations satisfying \eqref{eq:marked} and agreeing with $f$ on $S$.
\end{theorem}

An approximation of error $\delta$ has distortion at most $\delta$ and $\delta$-dense image. Under the curvature and diameter bounds the volume assumption is equivalent to $\dim X=n$.

The dimension restriction in the differentiable stability problem is thus a consequence of a codimension estimate valid in all dimensions.

\begin{corollary}[PL and differentiable stability]\label{cor:stability}
	Let $M$ and $N$ be closed connected smooth $n$-manifolds. Suppose $(M,g_i)$ and $(N,h_i)$ with $\sec(g_i),\sec(h_i)\ge -1$ converge to some Alexandrov space $X^n$. Then $M$ and $N$ are PL homeomorphic with respect to suitable smooth triangulations. They are diffeomorphic if $n\le6$.
\end{corollary}

\begin{proof}
	Interleave the sequences. Diameter and volume convergence give \eqref{eq:bounds}. Apply \autoref{thm:stability} to two sufficiently late consecutive terms. If $n\le6$, then $S=\varnothing$.
\end{proof}

Pro and Wilhelm \cite[Theorem B]{PW4} stated the unmarked differentiable conclusion in dimension four. Wilhelm \cite{Wilhelm} has announced PL stability and differentiable stability below dimension seven in joint work with Chambers and Pro. We give an independent proof.

Write $\Sing(f)$ for the set where a homeomorphism $f$ fails to be a local diffeomorphism.

\begin{remark*}
	In general one cannot take $f=F$ in \autoref{thm:stability}. Let $F$ be a PL homeomorphism between smoothly triangulated $n$-manifolds. If $F$ is a diffeomorphism off a subpolyhedron of codimension at least two, it is a diffeomorphism everywhere.

	Subdivide so that $F$ is simplicial. By the definition of a smooth triangulation \cite[\S20]{MS}, $F$ extends locally from each closed $n$-simplex to a diffeomorphism. Thus $\Sing(F)$ lies in the $(n-1)$-skeleton. Suppose regular points are dense in every facet. By continuity the extensions from the two sides agree to all orders on each facet. The $n$-simplices containing a given face are connected through facets containing that face. Thus all incident extensions have the same jets there. Taylor's formula applied successively to their derivatives shows that $F$ is smooth with nonsingular differential. Hence, if nonempty, $\Sing(F)$ contains a relatively open piece of a facet and has Hausdorff dimension $n-1$.
\end{remark*}

\begin{corollary*}
	Let $\Sigma$ be an exotic $7$-sphere. Every PL homeomorphism $F:\Sigma\to S^7$ in smooth triangulations satisfies $\dim_{\mathrm H}\Sing(F)=6$. For any $p\in\Sigma$ there is a bi-Lipschitz homeomorphism $f:\Sigma\to S^7$ with $\Sing(f)=\{p\}$.
\end{corollary*}

\begin{proof}
	The first assertion follows from the remark since $\Sigma$ and $S^7$ are not diffeomorphic. By Kondo and Tanaka \cite[Corollary~1.15]{KT}, there is a bi-Lipschitz homeomorphism from $\Sigma$ to $S^7$ which is a diffeomorphism off one point. Precomposing with a diffeomorphism of $\Sigma$ taking $p$ to that point gives the second assertion.
\end{proof}

For $n\ge7$, \autoref{thm:stability} gives $\dim_{\mathrm H}\Sing(f)\le n-7$ and the same bound for $f^{-1}$. The estimate is sharp.

\begin{theorem}\label{thm:sharp}
	Let $\Sigma$ be an exotic $7$-sphere and let $s\ge0$. Suppose
	\begin{equation*}
		f:\Sigma\times T^s\longrightarrow S^7\times T^s
	\end{equation*}
	is a homeomorphism. Then $\Sing(f)$ meets every fiber $\Sigma\times\{t\}$, $t\in T^s$. In particular, for product metrics,
	\begin{equation*}
		\HH^s(\Sing(f))\ge\vol(T^s).
	\end{equation*}
	For any $p\in\Sigma$, equality is attained by a bi-Lipschitz homeomorphism with $\Sing(f)=\{p\}\times T^s$.
\end{theorem}

Here $T^0$ is a point. By Galaz-Garc\'ia, Qian, Tadman and Tuschmann \cite[Theorem A and Corollary C]{GQTT}, the two products admit sequences of metrics as in \autoref{thm:stability} with the same limit and a fixed flat torus factor. Interleaving the sequences gives sharpness in dimension $7+s$.

To prove \autoref{thm:stability} we cut $M_i$ and $M_j$ into matching Voronoi cells. Our local model is a blow-up of the Alexandrov limit $X$ in which neighboring centers become vertices of the same metric cone. For two such vertices $a=(0,*)$, $b=(v,*)$ of $\R^p\times C(Z)$ and $x=(u,\zeta)$,
\begin{equation}\label{eq:bisector}
	\frac{d^2(x,a)-d^2(x,b)}2
	=\langle v,u\rangle-\frac{|v|^2}2 .
\end{equation}
Thus the bisector $d(x,a)=d(x,b)$ cuts only the Euclidean factor. The slice of a ball about $a$ is a truncated cone, possibly singular. Why should the corresponding slice on $M_i$ be a standard smooth disk?

The idea in \autoref{sec:slices} is to flow from a small disk to the boundary. Move one cut through the center and take normalized squared distances to two distant points in opposite normal directions. Their difference defines the slice. Their sum has small gradient, so we can subtract a large multiple of it from a strongly convex function. Both coefficients stay negative even with the Lagrange multiplier. Hessian comparison gives a unique nondegenerate minimum, hence a sublevel disk.

In \autoref{sec:weighted} we minimize the volume density of $X$. We may assume $k\le0$. At the minimizers the Bishop--Gromov ratios converge uniformly by compactness. In a blow-up at the scale of their separation, two minimizers thus have constant volume ratios and are both vertices. Varying the weights puts the bisectors in general position.

In \autoref{sec:proof} we remove small balls covering the points of nearly minimum density and divide their union into weighted Voronoi cells. On the remainder we again minimize the density of $X$. The minimum increases by a fixed amount, so we finish in finitely many steps. We put the cells back in reverse order because the part of a cell on its outer sphere need not be connected. In this order that part is already matched. The remaining boundary maps extend over disks by coning.

This gives PL stability in all dimensions. The first obstruction to smooth extension occurs in dimension seven, where gluing two standard disks can give an exotic sphere. In \autoref{sec:codimension} we use the fact that $\PL/O$ is $6$-connected with $\pi_7(\PL/O)\cong\Theta_7$ \cite{HM,KS,KM}. The complement of the $(n-7)$-skeleton retracts onto the dual $6$-skeleton. Hence the two smoothings are concordant there. We approximate the PL map there by a diffeomorphism with error tending to zero at the deleted set.

Finally, if a whole fiber in \autoref{thm:sharp} misses $\Sing(f)$, the smoothings agree near it after pullback by $f$. Every remaining obstruction has finite order and involves a circle direction. Passing to a finite torus cover would thus make the original products diffeomorphic, contrary to \cite[Corollary C]{GQTT}.

\section{Slicing a neighborhood of a cone point}\label{sec:slices}

We assume $n\ge2$ in this and the next section. Write $B_r(x)$ and $\clB_r(x)$ for open and closed balls and $d_a(x)=d(a,x)$. We use the metric at the scale under consideration for gradients and Hessians.

Our goal is \autoref{prop:slice}. Hessian comparison gives an upper bound for each squared distance but gives no such bound for their difference. We therefore keep track of the gradients of the individual functions.

By Alexander, Kapovitch and Petrunin \cite[Lemma~4]{AKP08}, a locally Lipschitz function whose second derivative along unit speed geodesics is at most $C$ in the sense of distributions can be approximated uniformly on relatively compact subdomains by smooth functions with Hessian at most $(C+o(1))g$. This holds for every $C\in\R$. We choose the approximation separately on each manifold.

In particular, for $a\in X$ choose $a_i\in M_i$ with $d_X(\varphi_i(a_i),a)\le2\eps_i$, where $\eps_i>0$ is the error of $\varphi_i$ and $\eps_i\to0$. Hessian comparison for $\tfrac12d_{a_i}^2$, in the barrier sense at the cut locus, gives smooth functions $u_{a,i}$ satisfying
\begin{equation}\label{eq:smoothing}
	|u_{a,i}-\tfrac12d_{a_i}^2|\le i^{-1},\qquad
	\hes u_{a,i}\le C(k,D)g_i .
\end{equation}
Once a center is chosen we use the same function in all subsequent steps.

For the remainder of this section, let $(Y_i,g_i,o_i)$ be complete smooth $n$-manifolds with $\sec_{g_i}\ge-\kappa_i$, where $0\le\kappa_i\to0$. Suppose that
\begin{equation}\label{eq:cone}
	(Y_i,o_i)\gh (Y,o)=(\R^p\times C(Z),(0,*)),\qquad \dim Y=n .
\end{equation}
We allow $C(Z)$ to be a point. All limits of points and functions refer to the same pointed approximations on balls of radii tending to infinity. At $x=(u,\zeta)\in Y$ write $|\zeta|=d(\zeta,*)$ and choose $z=(u,z')\in\R^p\oplus\R^{n-p}$ with $|z'|=|\zeta|$.

\begin{lemma}\label{lem:gram}
	Suppose each function in a finite list on $Y_i$ is smooth, has locally uniform upper Hessian bounds and converges locally uniformly to a function of one of the forms
	\begin{equation*}
		\tfrac12\bigl(|u-v|^2+|\zeta|^2\bigr),\qquad
		\langle e,u\rangle+\beta,\qquad v,e\in\R^p .
	\end{equation*}
	For every sequence $x_i\to x$ the Gram matrices of the gradients at $x_i$ converge to the Gram matrix of the corresponding vectors
	\begin{equation*}
		(u-v,z'),\qquad (e,0)
	\end{equation*}
	at $z$. The conclusion is independent of the choice of $z'$.
\end{lemma}

\begin{proof}
	By polarization it suffices to prove convergence of the gradient norms for each function and each sum of two functions. Write $f_i\to f$ for such a sequence. Completing the square shows that, up to an additive constant, $f$ is linear in $u$ or a positive multiple of $d_{(v,*)}^2$ for some $v$. In either case $|\nabla f|(x)$ is the length of the corresponding vector or sum of vectors at $z$. Indeed, every radius from $(v,*)$ extends beyond its endpoint.

	Petrunin's local argument \cite[Lemma~1.3.4]{Pet07} gives $|\nabla f|(x)\le\liminf_i|\nabla f_i(x_i)|$. For the reverse inequality, follow a unit speed geodesic from $x_i$ in the direction of steepest descent for a short time $t$ to $y_i$. If the gradient vanishes take any direction. The upper Hessian bound gives
	\begin{equation*}
		t|\nabla f_i(x_i)|\le f_i(x_i)-f_i(y_i)+\tfrac12 Ct^2 .
	\end{equation*}
	Any limit $y$ of the $y_i$ lies in $\clB_t(x)$, so $f(x)-f(y)\le t|\nabla f|(x)$ by the explicit form of $f$. Letting first $i\to\infty$ and then $t\downarrow0$ proves the claim. On a fixed manifold the same estimate shows that smoothing preserves a Lipschitz bound up to $o(1)$ on smaller balls.
\end{proof}

Suppose $s_i$ satisfies the assumptions of \autoref{lem:gram} for $\tfrac12d_o^2$. A consequence we will use is that on each fixed annulus $0<a\le d_{o_i}\le b$,
\begin{equation}\label{eq:radial}
	\left|\nabla s_i(x)+d_{o_i}(x)v_i\right|=o(1)
\end{equation}
for every initial unit direction $v_i$ from $x$ to $o_i$. Indeed, take a sequence $x_i\to x$ in the annulus. Extend the limiting radius beyond $x$ by a fixed small distance $t$ and lift the endpoint to $Y_i$. By triangle comparison the initial unit direction from $x_i$ to this lift is $-v_i+o(1)$. The upper Hessian bound along this segment gives $-ds_i(v_i)\ge d_o(x)-O(t)-o_i(1)$. Now use $|\nabla s_i(x_i)|\to d_o(x)$ and let $t\downarrow0$.

To find a small disk in the slice, we need a strongly convex function whose Hessian has a positive lower bound independent of $i$.

\begin{lemma}\label{lem:convex}
	There are constants $0<a<1/4$ and $c,\gamma,L>0$ such that for all large $i$ there is a smooth function $H_i$ on $B_a(o_i)$ satisfying $H_i(o_i)=0$ and
	\begin{equation}\label{eq:growth}
		\hes H_i\ge c g_i,\qquad |\nabla H_i|\le L,\qquad
		H_i(x)\ge\gamma d_{o_i}(x)-o(1).
	\end{equation}
	The error is uniform on $B_a(o_i)$.
\end{lemma}

\begin{proof}
	By (9) in the proof of \cite[Lemma~4.7]{Kap02}, Perelman's strictly concave function on $Y$ decreases at least linearly from its maximum at $o$. Kapovitch \cite[Lemma~4.2]{Kap02} shows that, for fixed parameters, its lifts are uniformly Lipschitz and uniformly strongly concave on a ball of fixed radius about $o_i$. Uniform convergence gives the same linear bound up to $o(1)$. We smooth on a smaller ball as above, change the sign and normalize at $o_i$.
\end{proof}

We now prove the disk assertion. The zero set below is cut out by equalities alone. We will deal with the remaining inequalities in \autoref{sec:weighted}. For a related construction of concave functions on the fibers of a submersion, see \cite[Lemmas 3.2 and 3.3]{PW3}.

\begin{proposition}\label{prop:slice}
	Under \eqref{eq:cone}, suppose $s_i$ satisfies the hypotheses of \autoref{lem:gram} with limit $\tfrac12 d_o^2$. Let $w_i\to w$ in $[2,3]$. Suppose
	\begin{equation*}
		B_i=\{s_i\le w_i/2\}\subset B_2(o_i).
	\end{equation*}
	Let $F_i$ be a smooth map to $\R^q$ near $\clB_2(o_i)$ whose components are linear combinations, with converging coefficients and constant terms, of a fixed finite list of functions satisfying \autoref{lem:gram} together with $s_i$. Suppose the limit of $F_i$ is
	\begin{equation*}
		F_\infty(u,\zeta)=Au+b,\qquad \rank A=q\le p ,
	\end{equation*}
	and $\dist(0,\{u:Au+b=0\})<\sqrt w$. Then, for all sufficiently large $i$,
	\begin{equation*}
		F_i^{-1}(0)\cap B_i\diff D^{n-q}.
	\end{equation*}
	In particular, the case $q=0$ gives $B_i\diff D^n$.
\end{proposition}

\begin{proof}
	We first move the slice through the center. After a fixed invertible change of rows the limiting map is $Eu-d$, where the rows $e_1,\ldots,e_q$ of $E$ are orthonormal and $|d|<\sqrt w$. We continue to write $F_i$ for the transformed map. When $q>0$, restriction to the Euclidean factor shows that in each limiting row the coefficients of the quadratic terms sum to zero. Thus by bilinearity of the Gram matrix the model gradients of the rows are $(e_j,0)$.

	Choose $R_i\to\infty$ sufficiently slowly and lift $(\mp R_i e_j,*)$ to $a^\pm_{j,i}$. More precisely, for each positive integer $R$ take $i$ so large that on $B_{3R}$ the pointed approximations in \eqref{eq:cone} have errors at most $1/R$ and $\kappa_iR^2\le1$. Increase $R$ along a diagonal. With a tilde denoting smoothing, put
	\begin{equation}\label{eq:poles}
		P_{j,i}^\pm=\frac{\widetilde{d^2}_{a^\pm_{j,i}}-R_i^2}{2R_i},
		\qquad G_{j,i}=\frac{P_{j,i}^+-P_{j,i}^-}{2}.
	\end{equation}
	On each fixed bounded ball we have
	\begin{equation}\label{eq:polebounds}
		P_{j,i}^\pm\longrightarrow\pm\langle e_j,u\rangle,\qquad
		\hes P_{j,i}^\pm\le \frac C{R_i}g_i .
	\end{equation}
	In fact, on the cone the corresponding normalized function is $\pm\langle e_j,u\rangle+d_o^2/(2R_i)$. The distance errors contribute $o(1)$ after division by $R_i$. At distance $t\le2R_i$ the Hessian comparison bound for half the squared distance is $t\sqrt{\kappa_i}\coth(t\sqrt{\kappa_i})$, with value $1$ when $\kappa_i=0$. This is bounded independently of $i$. Use the smoothing above on $B_{R_i/2}(o_i)$ with errors $o(1)$ before division, and extend smoothly outside a slightly smaller ball.

	Put $G_i=(G_{1,i},\ldots,G_{q,i})$. Apply \autoref{lem:gram} to the individual functions in \eqref{eq:polebounds} together with the original list, and then take linear combinations. On $\clB_2(o_i)$ we obtain uniformly
	\begin{equation}\label{eq:orthogonal}
		\begin{gathered}
		DG_iDG_i^*=I_q+o(1),\qquad |DF_i-DG_i|=o(1),\\
		\|P_{j,i}^++P_{j,i}^-\|_{C^1}=o(1).
		\end{gathered}
	\end{equation}
	These estimates follow along every convergent sequence of test points, hence uniformly by pointed compactness.

	Consider $F_{i,t}=(1-t)F_i+tG_i$, $0\le t\le1$. By \eqref{eq:orthogonal} its differential is surjective on $B_i$ for all large $i$. Also $\partial B_i$ is smooth by \eqref{eq:radial} and the convergence of $s_i$. At a limiting zero on the round boundary we have
	\begin{equation*}
		|z|^2=w,\qquad |Eu|^2=(1-t)^2|d|^2<w .
	\end{equation*}
	Thus the radial row has a nonzero projection onto the kernel of the other rows. In particular, if $q=n$ there are no boundary zeros for large $i$. Otherwise the zero sets are transverse to $\partial B_i$. On the total zero set solve $DF_{i,t}V=-\partial_tF_{i,t}$, imposing tangency to $\partial B_i$ there. Local solutions exist also on a collar of the boundary. Patch them by a partition of unity and integrate $(V,1)$ on the compact total zero set. It suffices to prove the assertion for the centered slice $T_i=G_i^{-1}(0)$ near $B_i$.

	There are points of $T_i$ at distance $o(1)$ from $o_i$. Indeed, $G_i(o_i)=o(1)$. Lift the segment from $G_i(o_i)$ to $0$ by $DG_i^*(DG_iDG_i^*)^{-1}$, starting at $o_i$. By \eqref{eq:orthogonal} the lift has length $o(1)$, hence stays in the ball. For $q=0$ we simply take $T_i=Y_i$ and omit all the constraints.

	Let $H_i,c,\gamma,L,a$ be as in \autoref{lem:convex}. The Hessian of $H_i|_{T_i}$ involves the second fundamental form of $T_i$, for which we have no bound. Fix $A_0>4(L+1)$ and put
	\begin{equation*}
		h_i=H_i-A_0\sum_{j=1}^q (P_{j,i}^++P_{j,i}^-).
	\end{equation*}
	By \eqref{eq:orthogonal}, $h_i-H_i$ tends to zero in $C^1$ on $B_a(o_i)$. Suppose $x\in T_i\cap B_{a/4}(o_i)$ is a critical point of $h_i|_{T_i}$. Then $\nabla h_i(x)=DG_i(x)^*\lambda_x$ for some $\lambda_x\in\R^q$. Since $|\nabla h_i|\le L+o(1)$, \eqref{eq:orthogonal} gives $|\lambda_x|\le2(L+1)$. Keep this multiplier fixed on $B_a(o_i)$. By \eqref{eq:poles},
	\begin{equation*}
		\begin{aligned}
		\mathcal L_x
		&=h_i-\langle\lambda_x,G_i\rangle\\
		&=H_i-\sum_j\bigl[(A_0+\lambda_{x,j}/2)P_{j,i}^+
		+(A_0-\lambda_{x,j}/2)P_{j,i}^-\bigr].
		\end{aligned}
	\end{equation*}
	For $q=0$ simply take $\mathcal L_x=h_i$. Both coefficients in each bracket are positive, so \eqref{eq:polebounds} gives, throughout $B_a(o_i)$,
	\begin{equation}\label{eq:positive}
		\hes\mathcal L_x\ge(c-2qA_0C/R_i)g_i\ge\tfrac c2 g_i .
	\end{equation}
	Since $\nabla\mathcal L_x(x)=0$ and $\mathcal L_x=h_i$ on $T_i$, the Hessian of $h_i|_{T_i}$ at $x$ is the restriction of $\hes\mathcal L_x(x)$ to $T_xT_i$. Thus $x$ is a nondegenerate local minimum.

	To rule out a second critical point, even on another component, join $x$ to any $y\in T_i\cap B_{a/4}(o_i)$ by a minimizing geodesic in $Y_i$. It stays in $B_a(o_i)$. Integrating \eqref{eq:positive} along it gives
	\begin{equation*}
		h_i(y)\ge h_i(x)+\tfrac c4 d(x,y)^2 .
	\end{equation*}
	If $y$ is also a critical point, interchanging $x$ and $y$ gives $x=y$.

	Choose $0<\mu<\gamma a/16$ and then $0<b<a/4$ with $(L+1)b<\mu/2$. By \eqref{eq:growth} the compact set
	\begin{equation*}
		K_i=T_i\cap\clB_{a/4}(o_i)\cap\{h_i\le\mu\}
	\end{equation*}
	lies in $B_{a/4}(o_i)\cap\operatorname{int} B_i$ and contains $T_i\cap B_b(o_i)$ in its relative interior. The latter is nonempty. The minimum is therefore attained in the interior and is the unique critical point in $T_i\cap B_{a/4}(o_i)$. In particular $\mu$ is a regular value there. Every component of $K_i$ contains a minimum in its interior, so there is only one component. The Morse lemma and the flow between regular levels give $K_i\diff D^{n-q}$.

	It remains to see that the part outside $K_i$ is a collar. On $T_i\cap B_i$ let $W_i$ be the orthogonal projection of $\nabla s_i$ onto $\ker DG_i$. Every limit point satisfies $Eu=0$. By joint Gram convergence,
	\begin{equation*}
		W_i=\nabla s_i+o(1),\qquad
		ds_i(W_i)=|W_i|^2=d_{o_i}^2+o(1).
	\end{equation*}
	Outside $\operatorname{int}_{T_i}K_i$ the last quantity is at least $b^2/2$. At $x\in\partial K_i$ put $r=d_{o_i}(x)$ and let $v$ be any initial unit direction towards $o_i$. Since $b\le r\le a/4$, we can use \eqref{eq:radial}. Applying \eqref{eq:growth} along this segment gives
	\begin{equation*}
		\begin{aligned}
		dh_i(W_i)&=-r\,dH_i(v)+o(1)\\
		&\ge H_i(x)-H_i(o_i)+\tfrac c2 r^2+o(1)\\
		&=\mu+\tfrac c2 r^2+o(1).
		\end{aligned}
	\end{equation*}
	Thus $W_i$ points out of $K_i$ and out of $B_i$ on the respective boundaries. Along $W_i/|W_i|^2$ the function $s_i$ increases at unit speed. Compactness gives finite hitting times at both ends, and transversality makes them smooth. This gives the required product collar and rules out any further component. If $q=n$, $K_i$ consists of a single point and the positive lower bound on $|W_i|$ excludes any other point of the slice.
\end{proof}

The change of equations in \autoref{prop:slice} is made for one slice at a time. We will only use the diffeomorphism type of the slice. There is no need to realize these changes by a simultaneous isotopy of the bisectors.

\section{Weighted Voronoi cells}\label{sec:weighted}

For the weighted Voronoi decomposition of a space covered by conic neighborhoods, see Lebedeva and Petrunin \cite[\S4]{LP}. Here the conic structure appears only after rescaling. Consider a ball about $a$ and the part of this ball on which the power with respect to $a$ is least. In the situation of \eqref{eq:bisector}, this amounts to cutting a round ball by affine inequalities. Some additional inequalities will come from the balls removed earlier. We first show that once the full equality slices are disks, imposing the inequalities causes no further topological difficulty.

Take a compact family of lists of bounded length on $\R^n$ of the form
\begin{equation*}
	S(z)=\tfrac12(|z|^2-w),\qquad L_h(z)=\langle a_h,z\rangle+b_h,
	\quad 1\le h\le m .
\end{equation*}
Here $2\le w\le3$. Suppose that at every common zero in $\clB_3(0)$ of any sublist of $S,L_1,\ldots,L_m$, the corresponding gradients are independent. We require this even at points where other inequalities fail.

Let $s,l_1,\ldots,l_m$ be smooth functions near a compact smooth domain $B=\{s\le0\}$ in a Riemannian $n$-manifold $M$. We say the error is at most $\eta$ if for each $x\in B$ there are $z\in\clB_{5/2}(0)$ and a linear isometry $T:T_xM\to\R^n$ such that
\begin{equation}\label{eq:model}
	\begin{aligned}
		|s(x)-S(z)|+|T\nabla s(x)-z|&\le\eta,\\
		|l_h(x)-L_h(z)|+|T\nabla l_h(x)-a_h|&\le\eta\qquad(1\le h\le m).
	\end{aligned}
\end{equation}
The same $z,T$ are used for all the functions at $x$. They may vary discontinuously with $x$.

\begin{lemma}\label{lem:cuts}
	For $I\subset\{1,\ldots,m\}$ let
	\begin{equation*}
		P_I=\{x\in B:l_h(x)=0\ (h\in I),\ l_h(x)\le0\ (h\notin I)\}.
	\end{equation*}
	Suppose that whenever the affine plane given by $L_h=0$, $h\in I$, meets $\{S\le0\}$, the full slice $B\cap\bigcap_{h\in I}\{l_h=0\}$ is diffeomorphic to $D^{n-|I|}$. For $I=\varnothing$ this means $B\diff D^n$.

	If the error in \eqref{eq:model} is sufficiently small, uniformly over the compact family, $P_I$ is empty if and only if the corresponding model piece is empty. If nonempty, $P_I$ is a manifold with corners of dimension $n-|I|$, diffeomorphic after rounding to a disk. Its boundary is the union of the sets obtained by imposing one further equality, including $s=0$. The part given by $s=0$ may have several connected components.
\end{lemma}

\begin{proof}
	Consider a sequence with errors tending to zero. After passing to a subsequence fix $m,I$ and let $S,L_h$ denote the limiting model. By \eqref{eq:model} we have transversality of all active constraints on the actual domains for large indices. If the limiting piece is empty, compactness shows that both the model and the actual pieces are eventually empty.

	Suppose the limiting piece is nonempty. Write $Az+b=(L_h(z))_{h\in I}$. At any feasible point the active rows are independent. We can therefore move within the equality plane in a direction decreasing each of the remaining active functions. We obtain $y$ satisfying
	\begin{equation*}
		Ay+b=0,\qquad |y|<\sqrt w,\qquad L_h(y)<0\quad(h\notin I).
	\end{equation*}
	The same strict inequalities hold for nearby models after a small correction solving their linear equations. Hence their pieces are nonempty and the full slice in the hypothesis is a disk. In \eqref{eq:model} we may use the limiting model with error $o(1)$.

	Let $F=(l_h)_{h\in I}$ and $H=F^{-1}(0)$. Since $A$ has full row rank, $DF$ is surjective throughout $B$ for large indices. Moreover $H$ meets $\partial B$ transversely. For $I=\varnothing$ take $H=M$. On $H$ consider the list
	\begin{equation*}
		G_t=\bigl(s,(l_h-t)_{h\notin I}\bigr),\qquad 0\le t\le T_0 ,
	\end{equation*}
	where $T_0$ is chosen so that $l_h-T_0<s-1$ on $H\cap B$ for all remaining $h$. The uniform bounds in \eqref{eq:model} allow a fixed $T_0$.

	Near $\max G_t=0$ no convex combination of the differentials of the nearly active entries vanishes on $TH$. Indeed, if this failed for arbitrarily small tolerances along the sequence, we could take limits of the test points in the model, the coefficients and the parameters $t$. The kernels of $DF$, transported by $T$, converge to $\ker A$ by the rank bound. At the limiting point $z$, $y-z$ belongs to $\ker A$. For an active affine row its evaluation is $L_h(y)-t<0$, and for an active round row it is $\langle z,y\rangle-w<0$. This contradicts the limiting relation.

	Convolve the maximum on the space of lists with a smooth symmetric nonnegative kernel of integral one supported in the ball of radius $\delta$. The resulting function $m_\delta$ lies between the maximum and the maximum plus $\delta$. Its differential is a convex combination of the coordinate differentials corresponding to entries within $2\delta$ of the maximum. For all small $\delta>0$ the domains
	\begin{equation*}
		\{x\in H\cap B:m_\delta(G_t(x))\le-\delta\}
	\end{equation*}
	are smoothly isotopic. Indeed their boundaries are regular by the preceding argument and stay in the interior of $B$. Lift $\partial_t$ near the compact moving boundary and cut the lift off in the spatial directions away from it. At $t=T_0$ the unique dominant entry is $s$, so the domain is $H\cap\{s\le-\delta\}$, diffeomorphic to the full slice by transversality. This includes a zero-dimensional slice.

	At $t=0$ the domain is an inner rounding of $P_I$. We record the collar for later use. On $H$ near $\partial P_I$ choose a smooth vector field decreasing all nearly active functions at a definite rate. Such a field is obtained locally by independence and then by a partition of unity. Starting on $\partial P_I$, flow until the rounded level is reached. For small $\delta$ this takes positive time $O(\delta)$, smooth on each face by transversality at the endpoint. In the other direction the first wall hit by the flow recovers the initial point. Rescaling the time on each trajectory gives a collar homeomorphism, smooth with injective differential on each face times the interval. Thus the rounded domain is a disk. The subsequence argument gives uniformity.
\end{proof}

We next choose the weights. For a matrix $A$ with $q>0$ rows let
\begin{equation*}
	\sv(A)=\inf\{|A^*u|:u\in\R^q,\ |u|=1\}.
\end{equation*}
We regard the empty list as independent. Let $\A$ be a finite set of centers and let $a\in\N_a\subset\A$. Suppose that each $\N_a$ contains at most $N$ centers and each center belongs to at most $N$ such sets. In the model at $a$ put
\begin{equation*}
	S_b(z)=\tfrac12(|z-v_b|^2-w_b),\qquad
	b\in\N_a,\quad v_a=0,\quad |v_b|\le6 .
\end{equation*}
The weights $w_b$ lie in $[2,3]$. There are also at most $n$ old affine functions $U_j$, with $|U_j(0)|\le20$ and $|\nabla U_j|\le3$. All coefficients may depend on the model, except that each center $b$ has a single weight $w_b$. The cell at $a$ is given by
\begin{equation}\label{eq:cell}
	S_a\le0,\qquad S_a-S_b\le0\quad(b\ne a),\qquad -U_j\le0 .
\end{equation}
Only the equations $S_b=0$ and $U_j=0$ will be used at smaller scales. We call these the primitive equations.

\begin{lemma}\label{lem:weights}
	Given $n,N$, there are $c_1,\ldots,c_n,\rho>0$ and a compact family $\Cgood$ of lists of the form \eqref{eq:cell} with the following property. If every $p$-tuple of old rows in each model has $\sv\ge c_p/2$, one can choose the weights so that both conditions below hold simultaneously in all models.
	\begin{enumerate}[label=\textup{(\alph*)},leftmargin=*]
		\item At any point of $\clB_3(0)$ where $q\le n$ primitive functions, at least one new, have absolute values at most $\rho$, their gradient rows have $\sv\ge3c_q$. No $n+1$ primitive functions have absolute values at most $\rho$ at a common point of this ball.
		\item Every list \eqref{eq:cell} belongs to $\Cgood$, and all lists in $\Cgood$ satisfy the independence condition of \autoref{lem:cuts}.
	\end{enumerate}
\end{lemma}

\begin{proof}
	Choose the weights independently and uniformly in $[2,3]$. In one model fix $p$ old equations and $h\ge1$ new primitive equations. On the affine plane cut out by the old equations apply Sard's theorem to the map whose components are the $h$ squared distances. For almost every choice of the $h$ weights the combined rows have full rank at every common zero. If $p+h>n$ the image has measure zero. For $h$ distinct differences $S_a-S_b$, first condition on $w_a$ and use the same argument with the remaining weights. When $S_a$ also occurs, row operations reduce the assertion to the primitive case.

	We need only test sublists containing at least one new sphere or one difference, since the old rows are already independent. For a test of $q\le n$ rows declare a choice bad if at some $z\in\clB_3(0)$ all residuals and the least row singular value are at most $\lambda$ in absolute value. For $q=n+1$ test only the residuals. On any compact parameter family with the required old rank bounds the probability of a bad choice tends uniformly to zero as $\lambda\downarrow0$. Otherwise pass to convergent parameters and thresholds tending to zero. The events are closed by compactness of the ball. Every choice of weights belonging to infinitely many of them admits a converging subsequence of witnesses $z$ and hence is exceptional for the limiting parameters. The reverse Fatou inequality for the indicators gives a contradiction.

	There are at most $T=T(n,N)$ tests per model. The event that some test fails in a model is independent of the collection of events in all models using disjoint sets of weights. Each model shares weights with at most $N^2$ others. Require each test to have failure probability less than $1/(4T(N^2+1))$.

	Choose the thresholds for the primitive tests in order $q=1,\ldots,n+1$. Every test involving a new row has $p<q$ old rows, so the constants needed for it have already been fixed. For $q\le n$ take $4c_q$ at most the threshold just obtained. Then choose thresholds for the tests involving differences and take $\rho$ smaller than all thresholds. By the symmetric Lov\'asz local lemma \cite{EL}, a choice avoiding all bad events exists. Take $\Cgood$ to be the closure of the resulting local lists, allowing all permitted data and ordering the finitely many types separately. The positive margins exclude a dependent zero in the closure. For lists longer than $n$ it suffices to consider sublists of length $n+1$.
\end{proof}

We now find the centers in $X$ for which the preceding two lemmas apply. We use Hausdorff measure normalized to agree with Riemannian volume and denote by $V_k(t)$ the volume of the ball of radius $t$ in the simply connected $n$-dimensional space form of curvature $k$.

Applying volume convergence \cite[Theorems~1.2 and~1.3]{DPG18} to a ball of radius greater than $D$ gives $\HH^n(X)=\lim_i\vol M_i\ge v$, hence $\dim X=n$. We will also use volume convergence on balls of fixed radius in pointed limits of rescalings of $X$. It applies since an $n$-dimensional Alexandrov space of curvature at least $k$ with its Hausdorff measure satisfies $\mathrm{RCD}((n-1)k,n)$ \cite{Petrunin,Gigli}. Metric spheres have zero $n$-dimensional measure by volume comparison.

For $x\in X$ set
\begin{equation*}
	\theta(x)=\lim_{t\downarrow0}\frac{\HH^n(B_t(x))}{V_k(t)} .
\end{equation*}
The quotients increase as $t$ decreases and are continuous in $x$ for fixed $t$. Hence $\theta$ is lower semicontinuous and $0<\min_X\theta\le\theta\le1$. Given a nonempty compact subset $E$ of $X$, let $m_E=\min_E\theta$. For any $\delta>0$ we have
\begin{equation}\label{eq:density}
	\inf_{x\in E}\frac{\HH^n(B_t(x))}{V_k(t)}\ge m_E-\delta
	\qquad\text{for all sufficiently small }t>0 .
\end{equation}
In fact the open sets on which the strict inequality holds increase to cover $E$. The balls in \eqref{eq:density} are balls in $X$, including when $x\in\partial E$.

Suppose we have already removed finitely many open balls. For each of them record its center $p_j$, scale $r_j$ and weight $w_j\in[2,3]$. Write
\begin{equation}\label{eq:power}
	f_j=\frac{d_{p_j}^2-w_jr_j^2}{2r_j},\qquad
	f_{j,i}=\frac{u_{p_j,i}-w_jr_j^2/2}{r_j} .
\end{equation}
The closed sets that remain are
\begin{equation*}
	E=\bigcap_j\{f_j\ge0\}\subset X,\qquad
	E_i=\bigcap_j\{f_{j,i}\ge0\}\subset M_i.
\end{equation*}
Initially $E=X$ and $E_i=M_i$. For $E\ne\varnothing$ and $\xi>0$ let $\A$ be a maximal $r$-separated subset of the compact set
\begin{equation}\label{eq:net}
	K=\{x\in E:\theta(x)\le m_E+\xi\}.
\end{equation}
For $a\in\A$ put
\begin{equation*}
	\N_a=\{b\in\A:d(a,b)\le6r\},\qquad
	\J_a=\{j:f_j(a)\le10r\}.
\end{equation*}
For $r\le1$, volume comparison bounds $|\N_a|$ by a fixed $N$, and the same bound holds for the number of sets $\N_b$ containing $a$. Fix the constants and the compact family of \autoref{lem:weights} for this $N$.

In passing to smaller scales we keep the following two properties.
\begin{enumerate}[label=\textup{(\roman*)},leftmargin=*]
	\item At each $x\in E$ at most $n$ of the $f_j$ vanish. For every $q$ of the vanishing functions and every sequence $\varphi_i(x_i)\to x$, the corresponding rows $\nabla f_{j,i}(x_i)$ have $\liminf\sv\ge c_q$. This is required along all subsequences, also when $x_i\notin E_i$.
	\item For every $j$ and every $x\in X$ with $d(p_j,x)=\sqrt{w_j}\,r_j$, there is $b\in X$ satisfying
	\begin{equation*}
		r_j/2\le d(x,b)\le2r_j,\qquad \angK p_jxb\ge\pi-\tau ,
	\end{equation*}
	where $\angK$ denotes the comparison angle in curvature $k$.
\end{enumerate}
By compactness and \eqref{eq:smoothing}, the first property implies that for large $i$ the domains $E_i$ have transverse corners. The second says that at the scale of the next cut the old radial direction has an almost opposite direction.

\begin{proposition}\label{prop:models}
	Given $\alpha>0$ sufficiently small, one can choose $\tau,\xi>0$, independently of the number of previous steps, with the following property. Suppose the old balls satisfy \textup{(i)} and \textup{(ii)}. For every sufficiently small $r>0$, every net as in \eqref{eq:net} and every $a\in\A$, there is a single choice of $v_b$ and $U_j$ as in \autoref{lem:weights}, for $b\in\N_a$ and $j\in\J_a$. In particular $|\J_a|\le n$ and any $q$ of the rows $\nabla U_j$ have $\sv\ge c_q/2$. With this choice the following hold.
	\begin{enumerate}[label=\textup{(\alph*)},leftmargin=*]
		\item On $\clB_{2r}(a_i)$, with distances measured in units of $r$, the functions
		\begin{equation*}
		\frac{u_{b,i}}{r^2}\quad (b\in\N_a),\qquad
		\frac{f_{j,i}}r\quad(j\in\J_a)
		\end{equation*}
		have error at most $\alpha$ relative to $\tfrac12|z-v_b|^2$ and $U_j(z)$, respectively, in the sense of \eqref{eq:model}. The same $z,T$ at each point work for all the functions.
		\item For $2\le w\le3$ the domain $\{u_{a,i}\le wr^2/2\}$ is a standard smooth closed $n$-disk contained in $B_{2r}(a_i)$. For every choice of local weights for which \eqref{eq:cell} belongs to $\Cgood$, the full slice hypothesis of \autoref{lem:cuts} holds for every sublist of affine constraints. Here $S_b$ is realized by $u_{b,i}/r^2-w_b/2$ and $U_j$ by $f_{j,i}/r$.
		\item All the new centers at scale $r$ satisfy \textup{(ii)} for every weight in $[2,3]$.
	\end{enumerate}
	The bound on $r$ may depend on the preceding finite data. Parts \textup{(a)} and \textup{(b)} hold for all sufficiently large $i$, uniformly over the weights specified there.
\end{proposition}

\begin{proof}
	We first prove (a) and (b), including the bounds on the old rows, for all sufficiently small $\tau,\xi$. Suppose otherwise. For some fixed $\alpha$ there are failing stages with $\tau_\nu,\xi_\nu\to0$. At each such stage the old data are fixed and there are arbitrarily small failing scales. Choose one, denoted by $r=r_\nu$, with a center $a=a_\nu$ at which no model works for all sufficiently large $i$. We can arrange that $r\to0$, that $r/r_j\to0$ uniformly over the old balls, and that \eqref{eq:density} holds on the current $E$ for all $t\le\nu r$ with $\delta=1/\nu$.

	We can impose two further conditions when choosing $r$. First, $|\J_a|\le n$, and every $q$ of the corresponding old rows have $\sv\ge3c_q/4$ at every $x_i$ with $d_X(\varphi_i(x_i),a)\le3r$, for all sufficiently large $i$. Second, for $j\in\J_a$ there is a point $b$ with
	\begin{equation*}
		r_j/3\le d(a,b)\le3r_j,\qquad \angK p_jab\ge\pi-\tau_\nu-1/\nu .
	\end{equation*}
	Indeed, for fixed old data these statements hold for all $a\in E$ once $r$ is small enough. Otherwise let $r\downarrow0$, pass to centers converging in $E$ and fix a sublist of the finite old list. All its functions vanish at the limit. For the first statement choose offending lifts with $i\to\infty$ and apply \textup{(i)}. For the second use \textup{(ii)} at the limit and continuity of comparison angles. This is where we need the freedom to decrease the scale after fixing the old balls.

	Pass to a pointed limit $(Y,o)$ of $(X,r^{-1}d,a)$, retaining the marked neighbors. Pass also to fixed list sizes and $m_E\to m\ge\min_X\theta>0$. For every $b\in\N_a$ and each fixed $L>0$, eventually
	\begin{equation*}
		m_E-\nu^{-1}\le\frac{\HH^n(B_{Lr}(b))}{V_k(Lr)}
		\le\theta(b)\le m_E+\xi_\nu .
	\end{equation*}
	Thus $Y$ is noncollapsed, has curvature at least zero and, by volume convergence, satisfies
	\begin{equation}\label{eq:volumecone}
		\HH^n(B_L(b_\infty))=m\omega_n L^n\qquad(L>0)
	\end{equation}
	at every limiting center. Here $\omega_n$ is the Euclidean unit ball volume.

	Apply the volume cone theorem of De Philippis and Gigli \cite[Theorem~1.1]{DPG} to \eqref{eq:volumecone} at radii $R$ and $2R$. Since $n\ge2$, the closed $R$-ball about $b_\infty$ is isometric to a ball of the same radius about the vertex of a metric cone. Rescaling at the center identifies this cone with $T_{b_\infty}Y$. Letting $R\to\infty$ shows that $Y$ is a cone with vertex $b_\infty$.

	By Lebedeva and Petrunin \cite[Proposition~3.3]{LP}, all the marked vertices lie in a common Euclidean factor. Taking this factor maximal, we write
	\begin{equation*}
		Y=\R^p\times C(Z),\qquad o=(0,*),\qquad b_\infty=(v_b,*),
	\end{equation*}
	where $v_a=0$ and $|v_b|\le6$. Every line through $o$ lies in $\R^p\times\{*\}$, since a line through the vertex of $C(Z)$ would split off another Euclidean factor \cite[\S7.15]{BGP}.

	Consider now $j\in\J_a$. After passing to a subsequence the functions
	\begin{equation*}
		h_j(x)=\frac{d_{p_j}(x)-d_{p_j}(a)}r
	\end{equation*}
	converge on bounded balls to a $1$-Lipschitz function. The segments from $a$ to $p_j$ and to the opposite point above give a line in $Y$ through $o$. In fact their rescaled lengths tend to infinity and shortening the hinges can only increase the comparison angles. The limiting values at distance $L$ on the two rays are $-L$ and $L$. To see the second equality, let $b_s$ be the point at distance $s=Lr$ on the segment to the opposite point, and let $\gamma_\nu$ be the comparison angle of the original hinge. Convexity of distance in the model of curvature $k\le0$ gives
	\begin{equation*}
		-s\cos\gamma_\nu\le d(p_j,b_s)-d(p_j,a)\le s .
	\end{equation*}
	Divide by $r$ and use $\gamma_\nu\to\pi$.

	Write $e_j$ for the positive unit direction of this line. At $x=(u,\zeta)$ the limiting function is bounded below by $L-d(x,(Le_j,*))$ and above by $-L+d(x,(-Le_j,*))$. As $L\to\infty$ both bounds tend to $\langle e_j,u\rangle$. By \eqref{eq:power} we have the exact identity
	\begin{equation*}
		\frac{f_j(x)}{r}=\frac{f_j(a)}{r}
		+\frac{d_{p_j}(a)}{r_j}h_j(x)+\frac{r}{2r_j}h_j(x)^2 .
	\end{equation*}
	Since $r/r_j\to0$, the quadratic term disappears on bounded balls. Taking limits of the coefficients we obtain
	\begin{equation*}
		\frac{f_j}{r}\longrightarrow U_j(u)=\beta_j+\lambda_j\langle e_j,u\rangle,
		\quad \beta_j\in[0,10],\quad \lambda_j\in[\sqrt2,\sqrt3].
	\end{equation*}
	Indeed $\beta_j=\lim f_j(a)/r$ and $\lambda_j=\lim d(p_j,a)/r_j$, since $0\le f_j(a)\le10r$.

	We now pass from $X$ to the smooth manifolds. For each fixed $\nu$ take $i$ sufficiently large that the rescaled approximation errors, the errors of the marked points and the errors in all rescaled function values are at most $1/\nu$ on balls of rescaled radius $\nu$. Also require $i^{-1}/r^2\le1/\nu$ and the lower bounds $3c_q/4$ for the old rows above. This is possible by \eqref{eq:smoothing}, since the scales and the finite lists are fixed before $i$ is chosen. Along every such diagonal with $i\to\infty$ the new functions converge to $\tfrac12d^2_{(v_b,*)}$ and the old ones to $U_j$. Their upper Hessian bounds in the metric $r^{-2}g_i$ are $C$ and $Cr/r_j$, respectively. Hence \autoref{lem:gram} applies to the entire list. In particular, by the rank bounds at the chosen lifts, each $q$-tuple of the limiting old rows has $\sv\ge c_q/2$.

	Use these limiting coefficients as the model for each stage of the subsequence, identifying the local index sets and viewing $\R^p$ as the first $p$ coordinates of $\R^n$. At a test point tending to $(u,\zeta)$ take $z=(u,z')$ with $|z'|=|\zeta|$. Two finite tuples of vectors with the same Gram matrix differ by an orthogonal transformation. By compactness the analogous approximation holds for bounded tuples whose Gram matrices approach one another. This gives (a). More explicitly, if (a) failed for this model at arbitrarily late indices in infinitely many stages, we could select such indices for the preceding diagonal and take a limit of the offending points, a contradiction.

	For (b) the global value estimate in \eqref{eq:smoothing} gives containment in $B_{2r}(a_i)$. For the round disks use \autoref{prop:slice} with $q=0$ on any failing diagonal, passing to converging weights. If the assertion about full slices fails for these same models, choose a failing diagonal with a fixed sublist and weights converging to a list in $\Cgood$. Feasibility in the closed model ball passes to the limit by compactness. The limiting affine rows are independent and their plane meets the open ball. Otherwise at its nearest point to the origin the round row would be in their span, contradicting transversality in $\Cgood$.

	All these rows are supported on the Euclidean factor. For the old functions this follows from the expression for $U_j$, and for the new bisectors \eqref{eq:bisector} gives
	\begin{equation*}
		S_a(z)-S_b(z)=\langle v_b,u\rangle+
		\tfrac12(w_b-w_a-|v_b|^2).
	\end{equation*}
	Thus the number $q$ of rows is at most $p$. The actual equations are linear combinations with converging coefficients of precisely the functions to which we just applied \autoref{lem:gram}. By \autoref{prop:slice} the full slice is a smooth $D^{n-q}$, a contradiction. This proves (a) and (b) for the same model before any weights are chosen.

	Finally fix a positive $\tau$ within the range just obtained. If (c) failed for arbitrarily small $\xi$, repeat the volume argument with $\xi_\nu\to0$, retaining a point on the offending sphere. In the limiting cone extend the radius from the corresponding vertex through that point a further unit distance. Lifting the endpoint to $X$ gives a point at distance $(1+o(1))r$ with comparison angle tending to $\pi$. This proves (c) after decreasing $\xi$.
\end{proof}

\section{PL stability}\label{sec:proof}

For $n=1$ the manifolds are circles of lengths tending to $2\diam X>0$. Parametrize them at constant speed by the circle of this limiting length. In these parameters every subsequence of the approximations has a further subsequence converging uniformly to an isometry onto $X$, by taking limits on a countable dense set and using vanishing distortion. Thus each approximation is uniformly $o(1)$ from such an isometry. Rotations or reflections in the parameters give the required maps, which are smooth and linear in arclength coordinates. Assume $n\ge2$ below.

Fix $\eps>0$. Take $N,c_q,\rho,\Cgood$ as in \autoref{lem:weights}. Choose $\alpha>0$ so that $2\alpha$ is within the tolerance of \autoref{lem:cuts} for $\Cgood$, $2\alpha<\rho$ and $\sqrt q\,\alpha<c_q$ for every $1\le q\le n$. Now fix $\tau$ and then $\xi$ by \autoref{prop:models}. We keep these constants fixed. At each step we first choose the scale, then the models, then the weights. Only after these choices do we discard finitely many terms of the sequence.

Starting with $E=X$ and $E_i=M_i$, suppose that $E$ is nonempty. Choose $r<\eps/12$ sufficiently small for \autoref{prop:models} and much smaller than all previous scales. Choose $\A$ as in \eqref{eq:net}, take the models just constructed and apply \autoref{lem:weights} to them simultaneously. For $a\in\A$ let
\begin{equation*}
	f_a=\frac{d_a^2-w_ar^2}{2r},\qquad
	f_{a,i}=\frac{u_{a,i}-w_ar^2/2}{r}.
\end{equation*}
The new remainders are
\begin{equation}\label{eq:remainder}
	E'=E\cap\bigcap_{a\in\A}\{f_a\ge0\},\qquad
	E'_i=E_i\cap\bigcap_{a\in\A}\{f_{a,i}\ge0\}.
\end{equation}
When we divide the functions by $r$ and multiply the metric by $r^{-2}$, the Gram matrix of the gradients is unchanged.

On $\clB_{2r}(a)$ all old functions with $j\notin\J_a$ are strictly positive. In fact, for $r/r_j$ sufficiently small,
\begin{equation*}
	f_j(a)>10r\quad\Longrightarrow\quad
	d(p_j,a)>\sqrt{w_jr_j^2+20rr_j}>\sqrt{w_j}\,r_j+3r .
\end{equation*}
All new functions with $b\notin\N_a$ are positive on the same ball, since $d(a,b)>6r$. The corresponding assertions hold on $\clB_{2r}(a_i)$ for all large $i$ by \eqref{eq:smoothing} and finiteness. Thus in $\{f_{a,i}\le0\}$ it suffices to compare $f_{a,i}$ with the other new functions in $\N_a$ and to impose the old constraints in $\J_a$.

We check that the construction can be repeated. Property \textup{(ii)} for each new center follows from \autoref{prop:models}(c). Let $x\in E'$ and suppose a list of vanishing functions at $x$ contains a new one, say $f_a$. Then $d(a,x)=\sqrt{w_a}\,r<2r$. Along any lifts tending to $x$, the corresponding functions divided by $r$ tend to zero. By \autoref{prop:models}(a) the primitive model functions have absolute values at most $\rho$ at a common point for all large indices. By \autoref{lem:weights}(a) at most $n$ functions vanish and for $q\le n$ the model rows have $\sv\ge3c_q$. Perturbing $q$ rows by at most $\alpha$ each decreases $\sv$ by at most $\sqrt q\,\alpha$. This proves \textup{(i)}, since the old rows alone already have the required bounds. In particular, we never have to pass an estimate for a difference of powers to the next step.

For a nonempty set $I\subset\A$ and a set $J$ of old indices define
\begin{equation}\label{eq:piece}
	C_i(I,J)=\left\{x\in E_i:
	\begin{array}{ll}
		f_{a,i}(x)=\min_{b\in\A} f_{b,i}(x)\le0 & (a\in I),\\
		f_{j,i}(x)=0 & (j\in J)
	\end{array}\right\}.
\end{equation}
Fix $a\in I$ independently of $i$. The piece is empty if $I\not\subset\N_a$ or $J\not\subset\J_a$. Otherwise it is cut out in the round domain $\{f_{a,i}\le0\}$ by
\begin{equation*}
	f_{a,i}-f_{b,i}\le0\quad (b\in\N_a\setminus\{a\}),\qquad
	-f_{j,i}\le0\quad(j\in\J_a),
\end{equation*}
with equality for $b\in I\setminus\{a\}$ and $j\in J$. In units of $r$ the error in \eqref{eq:model} is at most $2\alpha$. The model belongs to $\Cgood$, and \autoref{prop:models}(b) supplies both the round disk and all the required full slices. By \autoref{lem:cuts}, for all sufficiently large $i$ the piece is empty or is a manifold with corners which becomes a disk of dimension
\begin{equation}\label{eq:dimension}
	n-(|I|-1)-|J|
\end{equation}
after rounding. A negative value means that the piece is empty. The empty or nonempty alternative is decided by the same model for all large $i$. For this purpose we need only the model at the one chosen $a$.

If $x\in K$ then $d(x,a)\le r$ for some $a\in\A$. Since $w_a\ge2$, $f_a(x)\le-r/2$. Thus $E'\cap K=\varnothing$, and either $E'$ is empty or $m_{E'}>m_E+\xi$. The process stops in finitely many steps since $\theta\le1$. At the last step the smooth remainders are empty for all large $i$. Otherwise a limit of points in these remainders would belong to the empty final remainder in $X$. Only finitely many positive scales and finitely many functions have been used, so all the preceding conclusions hold on one common tail.

We now put the cells back. At a given step $E_i$ is the union of $E'_i$ and the cells $C_i(\{a\},\varnothing)$. Let $Z_{\ell,i}$ be the zero set in $E'_i$ of the function with index $\ell$, old or new. Directly from \eqref{eq:piece} and \eqref{eq:remainder} we have
\begin{align}
	C_i(I,J)\cap C_i(I',J')&=C_i(I\cup I',J\cup J'),\label{eq:intersection}\\
	C_i(I,J)\cap E'_i&=\bigcap_{\ell\in I\cup J}Z_{\ell,i}.\label{eq:round}
\end{align}
The second identity is the reason for reversing the order of the construction. For example, for a single new center the part of the cell on its outer sphere is exactly $Z_{a,i}$. We shall already have a map on this entire set when we come to the cell.

\begin{lemma}\label{lem:glue}
	For every two sufficiently large indices $i,i'$ the corresponding remainders at every stage admit smooth triangulations and a PL homeomorphism matching all the old zero sets and all the subsequently removed cells.
\end{lemma}

\begin{proof}
	By a smooth triangulation we mean a homeomorphism from a simplicial complex which on every closed simplex is a smooth embedding of full rank up to the boundary. We construct the triangulations and the maps together, starting with the empty final remainders.

	Suppose $E'_i$ and $E'_{i'}$ have been matched, with all corresponding zero sets matched subcomplexes. The boundary of a nonempty $C_i(I,J)$ in its equality submanifold consists of the set in \eqref{eq:round} together with the pieces
	\begin{equation*}
		C_i(I\cup\{b\},J)\quad(b\in\A\setminus I),\qquad
		C_i(I,J\cup\{j\})\quad(j\text{ old},\ j\notin J).
	\end{equation*}
	Indeed, by transversality a point is on the boundary precisely when a remaining inequality is active. The part in \eqref{eq:round} is already matched. Go through the pieces in increasing order of \eqref{eq:dimension}, beginning with the singletons. At each step the entire boundary has been matched. The maps agree on overlaps by \eqref{eq:intersection}, and distinct pieces of the same dimension meet only in pieces of lower dimension.

	For completeness, consider the extension over one such piece. Each simplex of the boundary triangulation lies in one of the indicated faces, after subdivision if necessary. Its inclusion in the equality submanifold is smooth with injective differential. Take the collar in the proof of \autoref{lem:cuts} and triangulate the prisms over these simplices compatibly. The collar map on a face times the interval has full rank, since the initial field is transverse to the face and the hitting time is positive. This gives a smooth triangulation on the inner boundary. By Whitehead's relative triangulation theorem it extends across the rounded disk \cite[\S20, Theorem of Whitehead]{MS}. By uniqueness up to PL homeomorphism of a smooth triangulation \cite{Whitehead,MS}, this is a standard PL disk. Adding the product collar gives a standard PL disk as well.

	Every PL homeomorphism of the boundaries of two standard PL disks extends to a PL homeomorphism of the disks. Identify them with simplices, subdivide their boundaries so that the prescribed map is simplicial and cone from interior points. This keeps the original boundary map. All common subdivisions here are taken in the PL structure already constructed on the shared faces. They extend across adjacent simplices. We never have to identify two independently chosen smooth triangulations by the identity map. Since all the complexes are finite, the extensions give a PL homeomorphism on the union.

	Finally, for an old index $j$ its zero set in $E_i$ is
	\begin{equation*}
		Z_{j,i}\ \cup\ \bigcup_{a\in\A} C_i(\{a\},\{j\}).
	\end{equation*}
	This is a matched subcomplex, as required for the next step of the reverse induction.
\end{proof}

\begin{proof}[Proof of the PL assertion in \autoref{thm:stability}]
	Apply \autoref{lem:glue} to the original manifolds. Each point and its PL image belong to corresponding cells about lifts of the same $a\in X$. Both cells lie within distance $2r$ of the respective lifts. Thus the distance in \eqref{eq:marked} is at most $4r+o(1)$, uniformly over the finitely many cells. Since $r<\eps/12$, this gives the required PL homeomorphism.
\end{proof}

\section{The codimension seven estimate}\label{sec:codimension}

We now have a PL homeomorphism in every dimension. To pass to a diffeomorphism on an open set we need to control the displacement near its frontier. In the following lemma we use any metric inducing the topology of the target.

\begin{lemma}\label{lem:smoothing}
	Let $F:M\to P$ be a PL homeomorphism of closed smoothly triangulated $n$-manifolds. Suppose $K\subset P$ is closed and $P\setminus K$ has the homotopy type of a CW complex of dimension at most six. For every $\eta>0$ there is a homeomorphism $f:M\to P$ such that
	\begin{equation*}
		\sup_{x\in M}d_P(f(x),F(x))<\eta,\qquad f=F\quad\text{on }F^{-1}(K),
	\end{equation*}
	and $f:M\setminus F^{-1}(K)\to P\setminus K$ is a diffeomorphism.
\end{lemma}

\begin{proof}
	Let $U=P\setminus K$. If $U=\varnothing$, take $f=F$. Otherwise proceed as follows. Restrict to $U$ the original smoothing $\sigma_0$ of $P$ and the smoothing $\sigma_1$ transported from $M$ by $F$. After subdivision $F$ is simplicial, so the two smoothings are compatible with the same PL structure. Since $\PL/O$ is $6$-connected, $[U,\PL/O]=0$. Thus the two smoothings of $U$ are concordant by Hirsch and Mazur \cite[Part II, Theorem 4.2 and p.~123]{HM}.

	Apply the controlled product theorem \cite[Part I, Main Theorem, p.~3]{HM} to the concordance on $U\times[0,1]$, with $\sigma_0$ at the bottom and $\sigma_1$ at the top. We obtain a diffeomorphism to $(U,\sigma_0)\times[0,1]$ fixed on the bottom. Since $U$ has no manifold boundary, it takes the top onto the top. The control can be any positive continuous function on $U\times[0,1]$. Using the product metric with the distance on $U$ inherited from $P$, we may therefore arrange that the restriction $h:(U,\sigma_1)\to(U,\sigma_0)$ satisfies
	\begin{equation*}
		d_P(h(y),y)<\min\{\eta/2,d_P(y,K)/2\}.
	\end{equation*}
	For $K=\varnothing$ use just $\eta/2$. Otherwise this estimate makes the extension of $h$ by the identity on $K$ continuous. The extension is a continuous bijection of the compact space $P$ onto itself, hence a homeomorphism. Compose it with $F$.
\end{proof}

\begin{proof}[Proof of \autoref{thm:stability}]
	Take the PL homeomorphism $F:M_i\to M_j$ constructed in \autoref{sec:proof} with error less than $\eps/2$. We choose $K\subset M_j$ so that \autoref{lem:smoothing} applies. In dimensions at most six take $K=\varnothing$.

	For $n\ge7$ take the $(n-7)$-skeleton of the target triangulation. In its barycentric subdivision retain the vertices corresponding to simplices of dimension at least $n-6$. Off $K$ their barycentric coordinates have positive sum. Set the other coordinates equal to zero and normalize the retained coordinates to sum to one. Straight line interpolation gives a deformation retraction onto the subcomplex spanned by the retained vertices. A strictly increasing chain of faces of dimensions $n-6,\ldots,n$ has at most seven members, so this subcomplex has dimension at most six.

	In dimension seven we can do better. Given $x\in M_i$, take $K=\{F(x)\}$. To compute the homotopy type of $M_j\setminus K$, choose a triangulation with $F(x)$ in the interior of a top simplex. For this purpose we can move the triangulation by a diffeomorphism. Retract the punctured simplex onto its boundary. In the connected dual graph take a spanning tree rooted at this simplex. Collapse the other top simplices in order of increasing distance from the root in the tree. At each step the facet shared with the parent is free, since the parent was the only other top simplex containing it. We are left with a complex of dimension at most six.

	In all cases $S=F^{-1}(K)$ is a subpolyhedron after subdivision in the original triangulations for $F$. Apply \autoref{lem:smoothing} with $\eta=\eps/4$. We have $f|_S=F|_S$ and $f(S)=K$. The change in the left side of \eqref{eq:marked} is at most $\eps/4$ plus the distortion of $\varphi_j$. This proves the theorem.
\end{proof}

Estimate \eqref{eq:marked} gives a uniform version of \autoref{cor:stability}.

\begin{corollary}\label{cor:uniform}
	Given $\eps>0$, there is $\delta=\delta(n,k,D,v,\eps)>0$ such that every Gromov--Hausdorff approximation of error less than $\delta$ between two closed connected Riemannian $n$-manifolds satisfying \eqref{eq:bounds} is uniformly within $\eps$ of a homeomorphism with the exceptional sets of \autoref{thm:stability}. It is also within $\eps$ of a PL homeomorphism in suitable smooth triangulations.
\end{corollary}

\begin{proof}
	Suppose there are counterexamples $a_i:M_i\to N_i$ with errors tending to zero. By Gromov precompactness we can assume $N_i\gh X$. Take approximations $b_i:N_i\to X$ of errors tending to zero. Interleave the two sequences, using $b_i$ on $N_i$ and $b_i a_i$ on $M_i$. For either map $f_i:M_i\to N_i$ supplied by \autoref{thm:stability} with error $\eps/2$ we have
	\begin{equation*}
		\sup_x d_{N_i}(a_i(x),f_i(x))
		\le\sup_x d_X(b_i a_i(x),b_i f_i(x))+o(1)
		<\eps/2+o(1),
	\end{equation*}
	a contradiction.
\end{proof}

In particular, for $n\le6$ any two such manifolds at sufficiently small Gromov--Hausdorff distance are diffeomorphic. The distance bound depends only on $n,k,D,v$.

Let us see what happens in the examples of \cite[Theorem A]{GQTT}. For $c>0$ sufficiently small their common limit is the completion of
\begin{equation*}
	\bigl((0,\pi)\times S^6,\,du^2+c^2\sin^2 u\,g_{\mathrm{rd}}\bigr).
\end{equation*}
The density is $c^6$ at the two poles and $1$ elsewhere. Taking $\xi<1-c^6$ in \eqref{eq:net}, we begin with just two disjoint balls. Neither tangent cone at the poles splits off a line, and there are no bisectors in either ball. By the case $q=0$ of \autoref{prop:slice}, applied as in \autoref{prop:models}, the corresponding domains on the approximating manifolds are standard smooth $7$-disks. When we put these disks back, we have to extend the maps already given on their boundaries. This is exactly where the attaching diffeomorphism in the description of a homotopy sphere as $D^7\cup_\psi(-D^7)$ enters. If $\psi$ extended to a diffeomorphism of the disk, we could absorb it into the parametrization of that disk and the sphere would be standard.

Taking products with a torus gives the examples in higher dimensions. Nondiffeomorphism of the products tells us that $\Sing(f)$ is nonempty. To estimate its dimension we need to see what happens near a whole fiber.

\begin{proof}[Proof of \autoref{thm:sharp}]
	Let $g:\Sigma\to S^7$ be the bi-Lipschitz homeomorphism in the introduction with $\Sing(g)=\{p\}$. Then $\Sing(g\times\mathrm{id}_{T^s})=\{p\}\times T^s$, which gives equality.

	For $s=0$ the lower bound follows from the choice of $\Sigma$. Suppose $s>0$ and write $M=\Sigma\times T^s$. If $\Sing(f)$ misses a fiber, take the corresponding point of $T^s$ as the origin. The product smoothing of $M$ and the smoothing pulled back by $f$ from $S^7\times T^s$ then agree on a neighborhood of $\Sigma\times\{0\}$.

	Here $f$ is an arbitrary homeomorphism, so we compare smoothings of a fixed topological manifold. Their difference is a class in $[M,\TOP/O]$. It vanishes precisely when the smoothings are concordant. Its restriction to an open subset is the difference of the restricted smoothings. Pulling back both smoothings by a covering pulls back the difference class by the same map. These facts follow from the classification by stable reductions of the tangent microbundle \cite[Essay IV, Theorem 10.1]{KS}. For naturality under coverings see Davis \cite[Appendix, p.~195]{FKS}. We adapt his argument to the pair consisting of the product and one fiber.

	Since $\TOP/O$ is an infinite loop space \cite[p.~216]{BV}, the natural splitting of the suspension of a product \cite[Proposition~4I.1]{Hat} decomposes $[M,\TOP/O]$ into summands indexed by the nonempty subsets of the factors $\Sigma,S^1,\ldots,S^1$. The component of the difference class corresponding to $\Sigma$ alone is its restriction to $\Sigma\times\{0\}$, which vanishes since the smoothings agree near this fiber.

	Every other summand involves $b\ge1$ circle factors. It is $\pi_b(\TOP/O)$ or $\pi_{7+b}(\TOP/O)$ according as $\Sigma$ is omitted or included. The covering $(x,t)\mapsto(x,mt)$ acts on this summand by multiplication by $m^b$, the degree on the corresponding smash product. The groups are finite by \cite[Essay V, Theorem 5.5]{KS} and \cite{KM}. Taking $m\ge2$ divisible by their orders makes the pullback of the difference class zero.

	Take the same covering on $S^7\times T^s$. Since $m\mathbb Z^s$ is characteristic in $\mathbb Z^s$, $f$ lifts to a homeomorphism between the covers. Its difference class is the pullback of the original one and hence vanishes. Both covers carry the original product smoothings. Since concordant smoothings are diffeomorphic \cite[Essay I, Theorem 4.1]{KS}, we would obtain a diffeomorphism $\Sigma\times T^s\to S^7\times T^s$, contrary to \cite[Corollary C]{GQTT}.

	Thus every fiber meets $\Sing(f)$. The projection is $1$-Lipschitz for the product metric, which gives the asserted measure estimate.
\end{proof}

Disclosure of AI use. The authors used ChatGPT to explore mathematical ideas, examine arguments, and improve the exposition of this paper. Our starting point was the observation that dimension seven, where differentiable stability first fails, is precisely the first dimension in which a twisted sphere can be exotic. Discussions with AI helped us understand the mechanism behind this coincidence in terms of the obstruction to extending boundary diffeomorphisms over disks, and led us to find the codimension-seven estimate in arbitrary dimensions. The authors take full responsibility for the mathematical content of this paper.

\renewcommand*{\bibfont}{\small}
\setlength{\bibitemsep}{2pt}
\printbibliography
\end{document}